\documentclass[11pt,a4paper]{article}
\usepackage[T1]{fontenc}
\usepackage[utf8]{inputenc}
\usepackage{lmodern}
\usepackage{amsmath,amssymb,amsthm,mathtools}
\usepackage{enumitem,microtype}
\usepackage[a4paper,left=27mm,right=27mm,top=27mm,bottom=30mm]{geometry}
\usepackage[colorlinks=true,linkcolor=blue,citecolor=blue,urlcolor=blue]{hyperref}

\newtheorem{theorem}{Theorem}[section]
\newtheorem{corollary}[theorem]{Corollary}
\newtheorem{lemma}[theorem]{Lemma}
\newtheorem{proposition}[theorem]{Proposition}
\theoremstyle{definition}
\newtheorem{definition}[theorem]{Definition}
\newtheorem{example}[theorem]{Example}
\theoremstyle{remark}
\newtheorem{remark}[theorem]{Remark}
\newcommand{\Cay}{\operatorname{Cay}}
\setlist{itemsep=3pt,topsep=5pt}
\title{\Large\bfseries
  A Dichotomy for Sofic Approximations of Kazhdan Groups}
\author{Jonas Pinke and Andreas Thom}
\date{}
\hypersetup{
  pdftitle={A Dichotomy for Sofic Approximations of Kazhdan Groups},
  pdfauthor={Jonas Pinke and Andreas Thom},
  pdfsubject={Expander sofic approximations, square graphs, and completion of labelled cores}
}

\begin{document}
\maketitle
\begin{abstract}
We prove a dichotomy for expander sofic approximations of finitely generated
groups with property $(T)$. Every such approximation is label-preservingly
approximately isomorphic to one whose terms are either bipartite expanders
or absolute expanders, with a uniform spectral gap. If no character sends
every generator to $-1$, only the absolute alternative is needed.
We apply Kun's expander decomposition to the square graphs. In the absolute case we show that the entire square graph is an expander for all sufficiently large indices. In the bipartite case we extract a bipartite expander core, balance its two parts and complete the missing labels according to the bipartition.
We deduce consequences for independence ratios and local-global convergence,
and give a residually finite example exhibiting both alternatives.
\end{abstract}

\begin{NoHyper}
\renewcommand{\thefootnote}{}
\footnotetext{%
}
\end{NoHyper}

\section{Introduction}\label{sec:introduction}

A finitely generated group is called \emph{sofic} if any of its labelled
Cayley graphs admits a local approximation by finite labelled graphs. Such
sequences are called sofic approximations. Sofic groups were introduced by
Gromov \cite{Gromov1999}. The terminology and early dynamical applications
are due to Weiss \cite{weiss2000sofic}. For background and surveys, see
\cite{pestov2008hyperlinear,thom2018finitary}.
Throughout, we consider only sofic approximations of infinite groups.

A natural question is to what extent the global structure of a sofic
approximation is determined by the group.
It follows from Schramm's theorem on hyperfinite graph limits
\cite{schramm2008hyperfinite} that every sofic approximation
of an amenable group is hyperfinite. At the opposite end of the
spectrum, Kun proved Bowen's conjecture that every sofic approximation of
a Kazhdan group is approximately isomorphic to a vertex-disjoint union
of expander graphs \cite{kun2019soficapproximationspropertyt}.
A strengthening in the direction of coarse geometry was obtained by
Alekseev and Drigalla \cite{alekseev2025geometric}, who showed that every
sofic approximation of a Kazhdan group is approximately isomorphic to
one having geometric property \((T)\).
Alekseev and the second author \cite{alekseevThom2026centralizers} used Kun's
decomposition to describe the centralizers of sofic embeddings of
Kazhdan groups.

One consequence of Kun's theorem is that every sofic Kazhdan group
admits a sofic approximation by expanders. This observation, together
with the results in \cite{kunThom2019inapproximability} on
almost automorphisms of expander sofic approximations, played a key
role in OpenAI's construction of the first non-sofic group
\cite[Chapter~3]{OpenAI2026TenAdvances}, resolving the longstanding
question of whether every group is sofic. In fact, the construction
yields a non-sofic Kazhdan group.

The present article builds on Kun's result and asks a more refined
question for sofic approximations which themselves form an expander family.
Among expander graphs, two natural extreme cases are bipartite expanders
and absolute expanders, which remain uniformly far from bipartite in a
spectral sense. Can an expander sofic approximation be modified, up to
approximate isomorphism, so that every term belongs to one of these
two classes? We show that the answer is affirmative for Kazhdan groups.

We first make these two cases precise. A sequence of finite connected
$d$-regular graphs is an expander family if its Cheeger constants are
uniformly bounded away from zero. Equivalently, the Markov operators
have a uniform spectral gap at $1$. For $0<\rho<1$, a finite connected
$d$-regular graph $G$ is a \emph{$\rho$-bipartite expander} if it is
bipartite and
\[
 \sigma(M_G)\subseteq\{-1,1\}\cup[-1+\rho,1-\rho].
\]
It is a \emph{$\rho$-absolute expander} if
\[
 \sigma\!\left(M_G\big|_{\mathbf1^\perp}\right)
 \subseteq[-1+\rho,1-\rho].
\]
For a connected graph the eigenvalue $1$ is simple, and $-1$ occurs
exactly when the graph is bipartite. In the bipartite case $-1$ is
also simple and the spectrum is symmetric about zero.

Two sequences of finite labelled graphs are \emph{approximately
isomorphic} if they have label-preservingly isomorphic induced
subgraphs containing a proportion of vertices tending to one in
each sequence. The total vertex counts need not be identical.
Our graph conventions, including loops and multiplicities, are given
in Section~\ref{sec:preliminaries}. In particular, a regularly
$S$-labelled graph has one outgoing edge for each label in $S$,
and hence has degree $d=|S|$.

\begin{theorem}\label{MainTheorem}
Let $\Gamma$ be a group with property $(T)$ and let $S=S^{-1}$ be a
nonempty finite generating set. Suppose that $(G_n)$ is a sofic
approximation of $(\Gamma,S)$ by regularly $S$-labelled graphs which
form an expander family. Then there are $0<\rho<1$ and a sofic
approximation $(\widetilde G_n)$, label-preservingly approximately
isomorphic to $(G_n)$, such that every $\widetilde G_n$ is connected,
regularly $S$-labelled, of degree $|S|$, and satisfies exactly one
of the following:
\begin{enumerate}[label=\textup{(\roman*)}]
\item $\widetilde G_n$ is a $\rho$-bipartite expander;
\item $\widetilde G_n$ is a $\rho$-absolute expander.
\end{enumerate}
If there is no homomorphism $\chi:\Gamma\to\{\pm1\}$ such that
$\chi(s)=-1$ for every $s\in S$, then the sequence can be chosen
to consist entirely of $\rho$-absolute expanders.
\end{theorem}

\medskip
\noindent\textit{Remark.}
    In the absolute case, we do not need to modify the original graphs, as is shown in the proof of Theorem \ref{MainTheorem}. More precisely, the sequence \( (\tilde{G}_n)\) can be chosen so that \( \tilde{G}_n=G_n\) for all sufficiently large \(n\) for which \((ii)\) holds. In particular, if there is no homomorphism \( \chi: \Gamma \to \{\pm1\}\) such that \( \chi(s)=-1\) holds for every \(s\in S\), then \( G_n\) itself is a \( \rho\)-absolute expander for all sufficiently large \(n\). 
\par\medskip

The character in the theorem exists precisely when the Cayley graph
$\Cay(\Gamma,S)$ is bipartite, or equivalently when
$\langle S^2\rangle$ has index two in $\Gamma$. Its existence does
not force the approximating graphs to be close to bipartite. The example
in Section~\ref{sec:examples} exhibits both alternatives for the same
group and generating set. The theorem should also be compared with
\cite[Theorem~10]{abert2012dynamical}, where a related phenomenon
is obtained for expanding covering towers of regular graphs.

Write $i(G)$ for the maximum size of an independent set divided by
$|V(G)|$. This quantity is stable under approximate isomorphism.
The two alternatives in the theorem have the following consequence.

\begin{corollary}\label{IndNumbCorollary}
In the setting of Theorem~\ref{MainTheorem}, fix the output sequence
$(\widetilde G_n)$ and its constant $\rho$. Exactly one of the
following holds:
\begin{enumerate}[label=\textup{(\roman*)}]
\item Infinitely many $\widetilde G_n$ are bipartite expanders, and
\[
 \limsup_{n\to\infty}i(G_n)=\frac12.
\]
\item Only finitely many $\widetilde G_n$ are bipartite expanders, and
\[
 \limsup_{n\to\infty}i(G_n)\le\frac{1-\rho}{2-\rho}<\frac12.
\]
\end{enumerate}
If there is no character sending every element of $S$ to $-1$,
only the second alternative occurs.
\end{corollary}

We also record a formulation in terms of local-global convergence
\cite{hatami2014limits}, a notion based on the coloured neighbourhood
metric of Bollob\'{a}s and Riordan \cite{SparseGraphs}. This
strengthens ordinary local convergence by testing rooted
neighbourhoods together with all possible finite vertex-colourings.
It prevents the two regimes from alternating indefinitely.

\begin{corollary}\label{LocalGlobalCorollary}
Let $\Gamma$ have property $(T)$, let $S=S^{-1}$ be a nonempty finite
generating set, and let $(G_n)$ be a local-globally convergent,
regularly $S$-labelled sofic approximation of $(\Gamma,S)$ which
forms an expander family. Then there are $0<\rho<1$ and a
label-preservingly approximately isomorphic, regularly $S$-labelled
sofic approximation $(\widetilde G_n)$ such that, after discarding
finitely many terms, exactly one of the following holds:
\begin{enumerate}[label=\textup{(\roman*)}]
\item every $\widetilde G_n$ is a $\rho$-bipartite expander;
\item every $\widetilde G_n$ is a $\rho$-absolute expander.
\end{enumerate}
\end{corollary}

The proof of the main theorem is based on the square graph
construction. If $G$ is regularly $S$-labelled, then $G^2$ records
ordered paths of length two, with labels in $S\times S$ and
$M_{G^2}=M_G^2$. Thus spectral information near $-1$ for the original
graph becomes spectral information near $1$ for its square.
The connected components of $\Cay(\Gamma,S)^2$ are the cosets of
$N=\langle S^2\rangle$, a subgroup of index at most two. Since $N$
also has property $(T)$, Kun's decomposition applies to the square
graphs.

Section~\ref{sec:square} shows that all but a negligible number of the vertices lie in one or two components of the modified square graph. 

In the first case, we show that the square graph \(G_n^2\)
itself has a uniformly positive Cheeger constant for all
sufficiently large such \(n\). The identity \(M_{G_n^2}=M_{G_n}^2\)
then gives absolute expansion of \(G_n\).
In the second case, we extract a bipartite expander core,
balance its two colour classes and complete the labels
across the bipartition.
Section~\ref{sec:proofs} carries out these finite constructions and
proves the theorem and its corollaries. Section~\ref{sec:examples}
gives the residually finite example.

\medskip
\noindent
\textbf{AI Declaration.}
The authors developed the main ideas of this article in the spring
and summer of 2025.
Following OpenAI's work on non-sofic groups
\cite[Chapter~3]{OpenAI2026TenAdvances}, the authors were able to
simplify several arguments. OpenAI's GPT Astra was used
to develop these simplifications, to assist with the writing of
the manuscript, and to revise the final draft. The authors take
responsibility for the mathematical claims, proofs, and any
errors or omissions.
\section{Preliminaries}\label{sec:preliminaries}

We consider finite regular graphs, allowing loops and parallel edges. We shall also consider induced subgraphs, which need not be regular.
For vertex sets $A,B$ of a graph \(G\), we write $E_G(A,B)$ for the directed edges from $A$
to $B$, counted with multiplicity. The edge boundary of $A$ is
\(
 \partial_G A=E_G(A,V(G)\setminus A).
\)
The Cheeger constant of a finite graph \(G\) is
\[
 h(G)=\min_{0<|A|\le |V(G)|/2}\frac{|\partial_G A|}{|A|}.
\]
For a one-vertex graph we put $h(G)=+\infty$.
A sequence of finite graphs of uniformly bounded
degree is an \emph{expander family} if its Cheeger constants are uniformly
positive. For background, see \cite{kowalski2019introduction,hoory2006expander}.

Let \(\Gamma\) be a group with a nonempty finite symmetric generating set \(S\). A graph \(G\) is \emph{regularly \(S\)-labelled} if, for every vertex \(x\) and every \(s\in S\), there is exactly one outgoing edge labelled \(s\), and its reverse is labelled \(s^{-1}\). We write \(xs\) for the endpoint of this edge. Thus \(x\mapsto xs\) is a permutation of \(V(G)\) with inverse \(x\mapsto xs^{-1}\). Every regularly \(S\)-labelled graph is \(d\)-regular with \(d=|S|\).

A sequence \((G_n)_{n\in \mathbb{N}}\) of finite regularly $S$-labelled graphs is called a 
\emph{sofic approximation} of \( (\Gamma,S) \) if, for every fixed radius $r$, the
proportion of vertices \( x\in V(G_n) \) for which the \(r\)-ball around \(x\) is isomorphic, as a rooted \(S\)-labelled graph, to the $r$-ball around the identity in $\Cay(\Gamma,S)$ tends to one as \(n \to \infty \).

\begin{definition}\label{def:approximate-isomorphism}
Two sequences $(G_n)$ and $(\widetilde G_n)$ of regularly $S$-labelled
graphs are \emph{approximately isomorphic} if there are vertex sets
$U_n\subseteq V(G_n)$ and $\widetilde U_n\subseteq V(\widetilde G_n)$
such that the induced labelled graphs on these sets are isomorphic and
\[
 \lim_{n\to\infty}\frac{|U_n|}{|V(G_n)|}
 =\lim_{n\to\infty}\frac{|\widetilde U_n|}{|V(\widetilde G_n)|}=1.
\]
\end{definition}
This is the labelled analogue of the notion of approximate isomorphism considered in \cite{alekseev2025geometric}.

\begin{remark}\label{rem:negligible-changes}
Changing $o(|V(G_n)|)$ labelled edges on the same vertex set gives an
approximately isomorphic sequence.
Indeed, after removing the endpoints of the old and new edges that differ, the remaining induced graphs are isomorphic. Approximate isomorphisms also preserve soficity. 
\end{remark}

Recall that a finitely generated group $\Gamma$ has Kazhdan's property
$(T)$ if, for some, equivalently every, nonempty finite symmetric
generating set $S$, there is $\kappa>0$ such that the following holds.
For every unitary representation $\pi:\Gamma\to U(\mathcal H)$, the
averaging operator
\[
 A_S^\pi=\frac1{|S|}\sum_{s\in S}\pi(s)
\]
satisfies
\[
 \langle A_S^\pi\xi,\xi\rangle
 \le (1-\kappa)\|\xi\|^2
 \quad\text{for all }\xi\in(\mathcal H^\Gamma)^\perp.
\]
Thus property $(T)$ gives a uniform spectral gap at $1$ on the orthogonal
complement of the invariant vectors in every unitary representation.
For background on property \((T)\), see
\cite{Bekka_de_la_Harpe_Valette_2008}.

We use the following labelled form of Kun's expander decomposition.

\begin{theorem}[Kun's expander decomposition, labelled form]
\label{KunsTheorem}
Let $\Gamma$ be an infinite group with property $(T)$, let
$S=S^{-1}$ be a nonempty finite generating set, and let $(G_n)$ be a
regularly $S$-labelled sofic approximation of $(\Gamma,S)$.
Then there exist $h>0$ and a sequence of regularly
$S$-labelled graphs $(H_n)$ with $V(H_n)=V(G_n)$ such that
\[
 |E(G_n)\triangle E(H_n)|
 =o\bigl(|V(G_n)|\bigr),
\]
and every connected component of $H_n$ has Cheeger constant
at least $h$.
\end{theorem}

\begin{proof}[Explanation]
We use the construction following Theorem~2.1 in
\cite[Chapter~3, pp.~83--84]{OpenAI2026TenAdvances}.

The cited construction assumes that the generating set contains the
identity and that its label acts trivially. By temporarily adjoining
identity loops if necessary, we may assume that \(1\in S\).
Soficity then allows us to make the identity label act trivially by
changing \(o(|V(G_n)|)\) edges.

There is a constant \(h>0\), independent of \(n\), such that,
after this adjustment, the construction deletes \(o(|V(G_n)|)\)
edges to obtain a spanning subgraph whose connected components have
Cheeger constant at least \(h\). Vertices outside the
expander cores form singleton components. If an identity label was
temporarily adjoined, we now remove it. These loops contribute nothing
to edge boundaries, so their removal does not change the Cheeger
constants. Denote the resulting graph, with its inherited edge labels, by \(F_n\).

Consider a connected component \(C\) of \(F_n\). For each \(s\in S\),
the retained \(s\)-edges define a partial bijection of \(C\). Its domain
and image have equal cardinality, so their complements in \(C\) also
have equal cardinality. Any bijection between these complements
therefore extends the partial bijection to a permutation of \(C\).
For distinct inverse labels \(s\) and \(s^{-1}\), choose an extension
for one label and use its inverse for the other. For a self-inverse
label, the retained edges define a partial involution, which we complete
by fixing every vertex at which that label is missing.

Performing this completion on every component gives a regularly
\(S\)-labelled graph \(H_n\) on \(V(G_n)\). Every edge of \(F_n\)
is retained, and all added edges lie within its components. Hence
\[
 h(H_n[C])\ge h(F_n[C])\ge h.
\]
The number of edges added in the completion equals the number of deleted \(S\)-labelled edges and therefore is \(o(|V(G_n)|)\).
Including the initial adjustment, we obtain
\[
 |E(G_n)\triangle E(H_n)|=o(|V(G_n)|). \qedhere
\]
\end{proof}

We now recall the spectral facts used below. For a regularly $S$-labelled
graph, the Markov operator on $\ell^2(V(G))$ is
\[
 (M_Gf)(x)=\frac1d\sum_{s\in S}f(xs),\qquad d=|S|.
\]
The operator is
self-adjoint and has spectrum in $[-1,1]$. If $G$ is connected, its
eigenvalue $1$ is simple, and $-1$ occurs if and only if $G$ is bipartite;
in the latter case the spectrum is symmetric about zero. We use the
absolute and bipartite spectral classes defined in the introduction.
For a connected $d$-regular graph with at least two vertices, the
Cheeger inequality gives
\begin{equation}\label{eq:cheeger-spectral}
 \lambda_1(I-M_G)\ge\frac{h(G)^2}{2d^2},
\end{equation}
where $\lambda_1$ is the least positive eigenvalue. For further background on the spectral theory of expander graphs, see
\cite{hoory2006expander,kowalski2019introduction}.

A set \( X \subseteq V(G)\) is called independent if \( E_G(X,X) = \emptyset\).
For a finite graph $G$, let \(\alpha(G)\) denote the maximum cardinality of an independent set, and write $i(G)=\alpha(G)/|V(G)|$ for its normalised
independence number.
Counting edges from an independent set to its complement shows that
$i(G)\le1/2$ whenever $G$ is $d$-regular and $d>0$. In a bipartite
regular graph the two classes have equal size, so $i(G)=1/2$.
The following lemma shows that absolute expanders satisfy a uniformly stronger bound.

\begin{lemma}\label{lem:independence-bound}
If \(G\) is a \(\rho\)-absolute expander with \(0<\rho<1\), then
\[
 i(G)\le\frac{1-\rho}{2-\rho}
       =\frac{1}{2+\rho/(1-\rho)}.
\]
\end{lemma}

\begin{proof}
Write \(V=V(G)\) and choose an independent set \(X\subseteq V \) of
maximum size. We may assume that \(X\) is nonempty. Set
\[
 f=\mathbf{1}_X-\frac{|X|}{|V|}\mathbf{1}.
\]
Since \(X\) is independent, \(\langle M_G\mathbf{1}_X,\mathbf{1}_X\rangle=0\).
Using \(M_G\mathbf{1}=\mathbf{1}\), we obtain
\[
 \langle M_G f,f\rangle=-\frac{|X|^2}{|V|}
 \quad \text{and} \quad
 \|f\|^2=|X|\left(1-\frac{|X|}{|V|}\right).
\]
Since \(f\perp\mathbf{1}\), the lower spectral bound gives
\[
 \frac{|X|^2}{|V|}
 =-\langle M_G f,f\rangle
 \le (1-\rho)\|f\|^2
 =(1-\rho)|X|\left(1-\frac{|X|}{|V|}\right).
\]
Dividing by \(|X|\) and rearranging yields
\[
      i(G)=\frac{|X|}{|V|}\leq \frac{1-\rho}{2-\rho}.
\]
\end{proof}

We finish this section by recalling the labelled version of local-global convergence.
For integers \(r,k\ge1\), let \(\mathcal U^S_{r,k}\) be the finite set
of isomorphism classes of rooted \(r\)-balls in regularly
\(S\)-labelled graphs with vertex colours in \(\{1,\ldots,k\}\).

Let \(\operatorname{Prob}(\mathcal U^S_{r,k})\) denote the set of
probability measures on \(\mathcal U^S_{r,k}\). This is a compact
metric space with respect to the total variation distance
\[
 d_{\mathrm{TV}}(\mu,\nu)
 =
 \sup_{A\subseteq\mathcal U^S_{r,k}}
 |\mu(A)-\nu(A)|.
\]

For an arbitrary vertex colouring \(c:V(G)\to\{1,\ldots,k\}\),
let \(\mu^S_{r,k}(G,c)\) be the distribution of the rooted coloured
\(r\)-ball around a uniformly chosen vertex, and put
\[
 Q^S_{r,k}(G)
 =
 \bigl\{
 \mu^S_{r,k}(G,c):
 c:V(G)\to\{1,\ldots,k\}
 \bigr\}
 \subseteq\operatorname{Prob}(\mathcal U^S_{r,k}).
\]

We equip the space of nonempty compact subsets of
\(\operatorname{Prob}(\mathcal U^S_{r,k})\) with the Hausdorff metric
\[
 d_{\mathrm H}(A,B)
 =
 \max\left\{
 \sup_{\mu\in A}\inf_{\nu\in B}d_{\mathrm{TV}}(\mu,\nu),
 \sup_{\nu\in B}\inf_{\mu\in A}d_{\mathrm{TV}}(\mu,\nu)
 \right\}.
\]
A sequence \((G_n)\) of finite regularly \(S\)-labelled graphs is
\emph{local-globally convergent} if, for every \(r,k\ge1\), the sets
\(Q^S_{r,k}(G_n)\) converge in this metric space.
For further background on local-global convergence, see
\cite{hatami2014limits,abert2026space}.

\section{The square graph}\label{sec:square}

Let \(G\) be a regularly \(S\)-labelled graph, not necessarily finite.
The square graph \(G^2\) has vertex set \(V(G^2)=V(G)\) and labelled
edge set
\[
 E(G^2)
 =
 \left\{
 x\xrightarrow{(s,t)}(xs)t
 \;:\;
 x\in V(G),\ (s,t)\in S\times S
 \right\}.
\]
Each edge of \(G^2\) thus records a labelled path of length two in \(G\).
Its inverse label is given by \((s,t)^*=(t^{-1},s^{-1})\).
In particular, \(G^2\) is regularly \(S\times S\)-labelled, has degree
\(d^2\) when \(d=|S|\), and satisfies \(M_{G^2}=M_G^2\).
This identity explains the use of the square graph; spectral information
near \(-1\) becomes spectral information near \(1\).

\begin{lemma}\label{lem:even-subgroup}
Let \(\Gamma\) be a finitely generated group with finite symmetric
generating set \(S\), and let \(N\) be the group generated by
\(S^2=\{st:s,t\in S\}\). Then \(N\) is normal in \(\Gamma\) and
\([\Gamma:N]\le 2\). Moreover, \([\Gamma:N]=2\) if and only if there
is a homomorphism \(\chi:\Gamma\to\{\pm1\}\) with \(\chi(s)=-1\)
for every \(s\in S\). In that case \(N=\ker\chi\).
\end{lemma}
\begin{proof}
Fix \(s\in S\). Every word of even length in \(S\) represents an
element of \(N\), and every word of odd length represents an element
of \(sN\). Thus \(\Gamma=N\cup sN\), so \([\Gamma:N]\le2\) and
\(N\) is normal. If \([\Gamma:N]=2\), the quotient map
\(\Gamma\to\Gamma/N\cong\{\pm1\}\) sends every generator
to \(-1\). Conversely, any such homomorphism \(\chi\) has kernel of
index two containing \(N\), so \([\Gamma:N]\le2\) implies \(N=\ker\chi\).
\end{proof}

Apply the construction to \(Y=\Cay(\Gamma,S)^2\).
Every edge of \(Y\) has the form \(g\xrightarrow{(s,t)}gst\),
and the products \(st\) generate \(N\). Thus the components of \(Y\)
are precisely the left cosets of \(N\).
Left translation identifies each of them with the component
\(Y[N]\) of the identity.

At each vertex of \(Y[N]\), distinct pairs \((s,t)\) with the same
product give parallel edges with distinct labels. In \(\Cay(N,S^2)\)
these correspond to a single edge labelled \(st\).

\begin{lemma}\label{lem:square-locality}
If \((G_n)\) is a sofic approximation of \((\Gamma,S)\), then
\((G_n^2)\) converges locally to \(Y[N]\) rooted at the identity.

If, in addition, \(\Gamma\) has property \((T)\),
there are \(h_2>0\) and regularly \(S\times S\)-labelled graphs
\(H_n\) on \(V(G_n)\) such that
\[
 |E(G_n^2)\triangle E(H_n)|=o(|V(G_n)|)
\]
and every connected component of \(H_n\) has Cheeger constant
at least \(h_2\).
\end{lemma}
\begin{proof}
A correct labelled \((2r+2)\)-ball in \(G_n\) gives a correct
\(r\)-ball in \(G_n^2\), proving the first assertion.

For the second assertion, recall that \([\Gamma:N]\le2\) by
Lemma~\ref{lem:even-subgroup}. Hence \(N\) is infinite and has
property~\((T)\).
At each vertex of \(G_n^2\), identify the outgoing edges with the
same product \(g=st\) to obtain a single \(g\)-edge if their
endpoints agree, and discard them otherwise. This identification
respects edge reversal, so we may complete the resulting partial
bijections as in the explanation of Theorem~\ref{KunsTheorem}.
At every vertex with a correctly labelled \(2\)-ball in \(G_n\), the endpoints agree
for each product. Thus the completion adds only \(o(|V(G_n)|)\)
edges, and local convergence gives a sofic approximation of
\((N,S^2)\).

Apply Theorem~\ref{KunsTheorem} to this approximation and replace
each \(g\)-edge by one edge labelled \((s,t)\) for each factorisation
\(g=st\) with \(s,t\in S\). This preserves the components and
can only increase edge boundaries. Since each product has at most
\(|S|\) such factorisations, the claimed estimate follows.
\end{proof}

We next use expansion of the original graphs to show that almost all
vertices lie in at most two components of \(H_n\). The key is to
retain a large connected subgraph of \(G_n\) after deleting the
vertices where \(G_n^2\) and \(H_n\) differ.

\begin{lemma}\label{LargeSubsetInExpander}
Let \(F\) be a finite connected graph of maximum degree at most \(D\)
and Cheeger constant at least \(h>0\). If \(Z\subseteq V(F)\) satisfies
\[
 |Z|<\frac{h}{D+h}|V(F)|,
\]
then \(F[V(F)\setminus Z]\) has a connected component \(C\) such that
\[
 |V(F)\setminus C|\le\left(1+\frac{D}{h}\right)|Z|.
\]
\end{lemma}
\begin{proof}
Write \(W=V(F)\setminus Z\). If every component of \(F[W]\) had size
at most \(|V(F)|/2\), summing the boundary inequalities over all
these components would give
\[
 h|W|\le|\partial_F W|\le D|Z|,
\]
contrary to the hypothesis. Thus one component \(C\) has more than
\(|V(F)|/2\) vertices. The set \(W\setminus C\) has size at most
\(|V(F)|/2\), and its boundary consists of edges to \(Z\). Hence
\(h|W\setminus C|\le D|Z|\). Adding \(|Z|\) proves the assertion.
\end{proof}

\begin{proposition}[At most two essential square components]
\label{TwoEssentialComponentsProp}
Let \((G_n)\) be a sequence of finite regularly \(S\)-labelled
graphs, where \(S\) is fixed, \(d=|S|\ge1\), and \(h(G_n)\ge h_1>0\).
Let \(H_n\) be regularly \(S\times S\)-labelled graphs on \(V(G_n)\)
such that
\[
 |E(G_n^2)\triangle E(H_n)|=o(|V(G_n)|).
\]
Then there are \(\theta_n\to0\) and, for all sufficiently large \(n\),
components \(X_n,Y_n\) of \(H_n\), possibly equal, such that
\[
 |X_n\cup Y_n|=|V(G_n)|-o(|V(G_n)|)
\]
and
\begin{align*}
 |E_{G_n}(X_n,Y_n)|&\ge(1-\theta_n)d|X_n|,\\
 |E_{G_n}(Y_n,X_n)|&\ge(1-\theta_n)d|Y_n|.
\end{align*}
Here components are identified with their vertex sets.
\end{proposition}

\begin{proof}
Let \(R_n\) be the set of vertices at which some outgoing edge of
\(G_n^2\) has a different endpoint in \(H_n\) for the same label.
Then \(|R_n|=o(|V(G_n)|)\). Applying Lemma~\ref{LargeSubsetInExpander}
to \(G_n\) with \(Z=R_n\), we obtain, for all sufficiently large \(n\),
a connected component \(P_n\) of \(G_n[V(G_n)\setminus R_n]\) with
\[
 b_n:=|V(G_n)\setminus P_n|
 \le\left(1+\frac{d}{h_1}\right)|R_n|=o(|V(G_n)|).
\]

Every path of even length in \(G_n[P_n]\) gives a path in \(H_n\)
by grouping consecutive edges in pairs. Fix \(x\in P_n\).
Any two vertices reached from \(x\) by paths of the same parity
in \(G_n[P_n]\) are joined by a path of even length. Hence all
vertices reached by paths of even length lie in one component
\(X_n\) of \(H_n\), and all those reached by paths of odd length
lie in one component \(Y_n\). If no path of odd length starts
at \(x\), put \(Y_n=X_n\).

Since \(G_n[P_n]\) is connected, \(P_n\subseteq X_n\cup Y_n\).
If \(X_n\ne Y_n\), every edge of \(G_n[P_n]\) joins the two
components, since appending an edge changes the parity of a path.

Interchanging \(X_n\) and \(Y_n\) if necessary, assume that
\(|X_n|\ge |Y_n|\). Every edge from \(X_n\) that does not end in
\(Y_n\) has at least one endpoint outside \(P_n\). Thus
\[
 |E_{G_n}(Y_n,X_n)|=|E_{G_n}(X_n,Y_n)|
 \ge d|X_n|-2db_n.
\]
Since \(|X_n|\ge |P_n|/2\), both estimates follow with
\(\theta_n=2b_n/|X_n|\to0\).
\end{proof}

Let \((G_n)\) be an expander sofic approximation of \((\Gamma,S)\),
where \(\Gamma\) is an infinite Kazhdan group.
By Lemma~\ref{lem:square-locality}, we can modify \(G_n^2\)
to obtain a graph \(H_n\) with expander components by changing
only \(o(|V(G_n)|)\) labelled edges.

Applying Proposition~\ref{TwoEssentialComponentsProp} to
\((G_n)\) and \((H_n)\), we see that, after discarding finitely
many initial terms, \((G_n^2)\) is approximately isomorphic to
\((H_n[X_n\cup Y_n])\), a sequence of graphs with at most two
expander components each. Indeed, removing the endpoints of the
changed edges from \(X_n\cup Y_n\) gives isomorphic induced subgraphs on \(|V(G_n)|-o(|V(G_n)|)\) vertices.

For the main theorem we also need to transfer this information
back to the original graphs. The following lemma records the
precise inputs for the two cases in Section~\ref{sec:cores}.

\begin{lemma}\label{lem:square-bridges}
In the setting of Proposition~\ref{TwoEssentialComponentsProp},
suppose in addition that every component of \(H_n\) has Cheeger
constant at least \(h_2>0\). For all sufficiently large \(n\), the
components \(X_n,Y_n\) can be chosen so that there is a nonempty
set \(P_n\subseteq V(G_n)\) with
\[
 |V(G_n)\setminus P_n|=o(|V(G_n)|),\qquad
 |\partial_{G_n}P_n|=o(|V(G_n)|),
\]
and the following properties:
\begin{enumerate}[label=\textup{(\roman*)}]
\item If \(X_n=Y_n\), then
\[
 |\partial_{G_n^2}A|\ge h_2|A|
\]
for each \(A\subseteq P_n\) satisfying \(0<|A|\le |P_n|/2\).

\item If \(X_n\ne Y_n\), the induced graph \(G_n[P_n]\) is
bipartite and
\[
 |\partial_{G_n}A|\ge h_1|A|
\]
for each \(A\subseteq P_n\) satisfying \(0<|A|\le |P_n|/2\).
\end{enumerate}
\end{lemma}

\begin{proof}
Take \(P_n,X_n,Y_n\) as in the proof of
Proposition~\ref{TwoEssentialComponentsProp}. The complement of
\(P_n\) has size \(o(|V(G_n)|)\), so
\[
 |\partial_{G_n}P_n|
 \le d|V(G_n)\setminus P_n|=o(|V(G_n)|).
\]

If \(X_n=Y_n\), then \(P_n\subseteq X_n\), and all outgoing edges
of \(G_n^2\) at vertices of \(P_n\) agree with those of \(H_n\).
Thus, when \(A\subseteq P_n\) and \(0<|A|\le |P_n|/2\le |X_n|/2\),
\[
 |\partial_{G_n^2}A|
 =|\partial_{H_n}A|
 =|\partial_{H_n[X_n]}A|
 \ge h_2|A|.
\]

If \(X_n\ne Y_n\), the sets \(P_n\cap X_n\) and \(P_n\cap Y_n\)
form a bipartition of \(G_n[P_n]\). The ambient expansion follows
from \(h(G_n)\ge h_1\), since \(|A|\le |P_n|/2\le |V(G_n)|/2\).
\end{proof}

In (i) we use the expansion of \(G_n\) to extend the boundary
estimate from subsets of \(P_n\) to all subsets of \(V(G_n)\)
of size at most \(|V(G_n)|/2\), with a possibly smaller constant.
In (ii) we extract an expanding core from the bipartite graph
\(G_n[P_n]\) and balance the two parts of its bipartition before completing
the labels.

We finish with the obstruction that rules out the bipartite
alternative when the generating set admits no parity character.

\begin{lemma}\label{lem:odd-relator}
Let \(\Gamma\) be generated by a nonempty finite symmetric set \(S\).
If there is no homomorphism \(\chi:\Gamma\to\{\pm1\}\) with
\(\chi(s)=-1\) for every \(s\in S\), then any sofic approximation of
\((\Gamma,S)\) has only finitely many bipartite terms.
\end{lemma}
\begin{proof}
By Lemma~\ref{lem:even-subgroup}, \(N=\Gamma\). Fix \(s\in S\).
Since \(S^2\) is symmetric, \(s^{-1}\in N\) is represented by a word
of even length in \(S\). Prepending \(s\) gives a word of odd length
\(\ell\) representing the identity. By soficity, for all sufficiently
large \(n\) there is a vertex of \(G_n\) with a correct \(\ell\)-ball.
The word gives a closed path of odd length at that vertex, so \(G_n\)
is not bipartite.
\end{proof}

\section{Absolute expansion and bipartite completion}\label{sec:cores}\label{sec:proofs}

We treat the two cases of Lemma~\ref{lem:square-bridges} separately.
When \(X_n=Y_n\), we show that \(G_n^2\) has a uniformly positive
Cheeger constant, so \(G_n\) itself is an absolute expander for all sufficiently
large such \(n\). When \(X_n\ne Y_n\), we extract a bipartite
expander core, balance the two parts of the bipartition and complete the labels
according to the bipartition.

\subsection{Induced expander cores}

For the bipartite case we need to pass from a bound on edge boundaries
in \(G\) to expansion inside an induced subgraph. We use a variant of
the extraction argument in
\cite[Chapter~3, pp.~83--84]{OpenAI2026TenAdvances}.

\begin{lemma}[Extracting an induced core]\label{lem:ordinary-core}
Let \(G\) be a finite graph and let \(P\subseteq V(G)\) be nonempty.
Fix \(h>0\) and suppose that
\(
 |\partial_G A|\ge h|A|
\)
for each \(A\subseteq P\) satisfying \(0<|A|\le |P|/2\).
Then there is a nonempty set \(C\subseteq P\) such that
\[
 |P\setminus C|\le\frac{2|\partial_G P|}{h},\qquad
 |\partial_G C|\le |\partial_G P|\qquad \text{and}\qquad h(G[C])\ge\frac h4.
\]
\end{lemma}
\begin{proof}
For \(W\subseteq P\), set
\[
 \Phi(W)=|\partial_G W|+\frac h2|P\setminus W|.
\]
Choose \(C\) to minimise \(\Phi\) among the nonempty subsets of \(P\).
The first two bounds follow from \(\Phi(C)\le\Phi(P)=|\partial_G P|\).

Let \(A\subseteq C\) with \(0<|A|\le |C|/2\).
When we remove \(A\) from \(C\), the boundary gains the edges
from \(C\setminus A\) to \(A\) and loses those from \(A\) to
\(V(G)\setminus C\). Hence
\begin{align*}
 0&\le \Phi(C\setminus A)-\Phi(C)\\
  &=2|E_G(A,C\setminus A)|-|\partial_G A|+\frac h2|A|\\
  &\le 2|E_G(A,C\setminus A)|-\frac h2|A|,
\end{align*}
where the last inequality uses \(|A|\le |P|/2\).
Thus \(|\partial_{G[C]}A|\ge (h/4)|A|\), as required.
\end{proof}

\subsection{The absolute case}

The estimate in Lemma~\ref{lem:square-bridges}\textup{(i)} applies
only to subsets of \(P_n\). Since \(P_n\) contains almost all
vertices, this estimate controls cuts of \(G_n^2\) for which both
sides contain a positive proportion of the vertices. For smaller
sets we use the expansion of \(G_n\) itself.

\begin{lemma}[Expansion of the square]\label{AbsoluteExpanderUpgrade}
In the setting of Lemma~\ref{lem:square-bridges}, let
\(0<h_1\le d\) be a common lower bound for \(h(G_n)\) and put \(\delta=\min\{h_1,h_2/2\}\).
For all sufficiently large \(n\) with \(X_n=Y_n\), we have
\[
 h(G_n^2)\ge\delta.
\]
In particular, \(G_n\) is a \(\rho\)-absolute expander with
\(\rho=\delta^2/(4d^4)\).
\end{lemma}

\begin{proof}
Fix \(n\) with \(X_n=Y_n\) and write \(G=G_n\), \(V=V(G)\)
and \(P=P_n\). Let \(A\subseteq V\) satisfy \(0<|A|\le |V|/2\),
and let \(B\) consist of \(A\) and all its neighbours in \(G\).

Suppose first that \(|B|\le |V|/2\).
Every edge leaving \(B\) starts at a vertex of \(B\setminus A\).
Prepending an edge from \(A\) to this vertex gives a path of length
two from \(A\) to \(V\setminus B\). Distinct boundary edges give
distinct edges of \(G^2\), since the paths have different last edges
and the square retains the ordered pair of labels. Hence
\[
 |\partial_{G^2}A|\ge |\partial_G B|\ge h_1|B|\ge h_1|A|.
\]

Suppose now that \(|B|>|V|/2\). Since \(|B|\le(d+1)|A|\), we have
\[
 |A|>\frac{|V|}{2(d+1)}.
\]
Let \(T\) be the smaller of \(A\cap P\) and \(P\setminus A\),
choosing either in case of equality. Then
\(|A|-|V\setminus P|\le |T|\le |P|/2\), so \(T\) is nonempty
for all sufficiently large \(n\).
Every edge of \(\partial_{G^2}T\) with both endpoints in \(P\)
belongs to \(\partial_{G^2}A\) after reversing its orientation
if necessary. At most \(d^2|V\setminus P|\) edges of
\(\partial_{G^2}T\) end outside \(P\).
Lemma~\ref{lem:square-bridges}\textup{(i)} therefore gives
\[
 \begin{aligned}
 |\partial_{G^2}A|
 &\ge |\partial_{G^2}T|-d^2|V\setminus P|\\
 &\ge h_2|A|-(h_2+d^2)|V\setminus P|.
 \end{aligned}
\]
Since \(|V\setminus P|=o(|V|)\), the last expression is at least
\((h_2/2)|A|\) for all sufficiently large \(n\), uniformly in \(A\).
This proves the Cheeger bound.

Finally, \(G^2\) is connected and \(d^2\)-regular.
If \(M_G f=\lambda f\) with \(f\perp\mathbf 1\) and \(f\ne0\),
then \(M_{G^2}f=M_G^2 f=\lambda^2 f\).
Applying the Cheeger inequality \eqref{eq:cheeger-spectral} to
\(G^2\) gives
\[
 1-|\lambda|\ge\frac{1-\lambda^2}{2}
 \ge\frac{\delta^2}{4d^4}. \qedhere
\]
\end{proof}

\subsection{The bipartite case}

The two parts of a bipartite induced core do not need to have the same size.
The following lemma balances them before completing the labels.

\begin{lemma}[Bipartite completion after balancing]
\label{lem:bipartite-completion}
Let \(G\) be a finite regularly \(S\)-labelled graph of degree \(d=|S|\).
Suppose that \(C\subseteq V(G)\) is nonempty and \(G[C]\) is bipartite
with bipartition \(A,B\) and \(h(G[C])\ge h_0\), where \(0<h_0\le d\).
Assume \(|A|\ge |B|\).
Then we can choose a set \(F\subseteq V(G)\setminus C\) with
\[
 |F|=|A|-|B|\le\frac{|\partial_G C|}{d}
\]
and a regularly \(S\)-labelled bipartite graph \(K\)
with bipartition \(A\) and \(B\sqcup F\) such that
\[
 G[C]\subseteq K\qquad\text{and}\qquad h(K)\ge\frac{h_0}{2}.
\]
The inclusion preserves labels and multiplicities.
\end{lemma}
\begin{proof}
The internal degree sums on the two parts are equal. Hence
\begin{align*}
 d\bigl(|A|-|B|\bigr)
 &=|E_G(A,V(G)\setminus C)|-|E_G(B,V(G)\setminus C)|\\
 &\le |\partial_G C|\le d|V(G)\setminus C|.
\end{align*}
We may therefore choose \(|A|-|B|\) vertices outside \(C\) to form \(F\).
Put \(B'=B\sqcup F\). We start with the edges of \(G[C]\) and the
vertices of \(F\) isolated.

For each \(s\in S\), the retained \(s\)-edges from \(A\) to \(B\)
define a partial bijection from \(A\) to \(B'\). Since
\(|A|=|B'|\), extend it to a bijection \(A\to B'\).
Label the reverse edges by \(s^{-1}\). As inversion permutes \(S\),
every vertex of \(B'\) has exactly one outgoing edge of each label.
This also covers \(s=s^{-1}\) and retains every labelled edge of
\(G[C]\).

Let \(T\subseteq V(K)\) with \(0<|T|\le |V(K)|/2\).
Take \(W=T\) or \(W=V(K)\setminus T\) so that
\(a=|W\cap C|\le |C|/2\), and put \(f=|W\cap F|\).
The edges of \(G[C]\) contribute at least \(h_0a\) to
\(|\partial_K W|\). All \(df\) edges from \(W\cap F\) end in \(C\),
and at most \(da\) of them end in \(W\cap C\). This gives at least
\(d\max\{f-a,0\}\) additional boundary edges. Thus
\[
 |\partial_K T|=|\partial_K W|
 \ge h_0a+d\max\{f-a,0\}
 \ge h_0\max\{a,f\}
 \ge\frac{h_0}{2}|T|,
\]
since \(h_0\le d\) and \(a+f=|W|\ge |T|\).
\end{proof}

\begin{lemma}[Bipartite expansion by cutting and completing]
\label{BipartiteExpanderUpgrade}
Let \(G\) be a finite regularly \(S\)-labelled graph of degree \(d=|S|\),
and let \(P\subseteq V(G)\) be nonempty. Suppose that \(G[P]\) is
bipartite. Fix \(h\in(0,d]\) and assume that
\(
 |\partial_G A|\ge h|A|
\)
for each \(A\subseteq P\) satisfying \(0<|A|\le |P|/2\).
Then we can choose a nonempty set \(C\subseteq P\) and a set
\(F\subseteq V(G)\setminus C\) with
\[
 |P\setminus C|\le\frac{2|\partial_G P|}{h},\qquad
 |\partial_G C|\le |\partial_G P|
 \qquad\text{and}\qquad
 |F|\le\frac{|\partial_G P|}{d}
\]
such that there is a connected bipartite regularly \(S\)-labelled
graph \(K\) on \(C\sqcup F\) satisfying
\[
 G[C]\subseteq K\qquad\text{and}\qquad h(K)\ge\frac h8.
\]
The inclusion preserves labels and multiplicities. Moreover, \(K\) is
a \(\rho\)-bipartite expander with \(\rho=h^2/(128d^2)\).
\end{lemma}
\begin{proof}
Lemma~\ref{lem:ordinary-core} supplies \(C\subseteq P\) with
\[
 |P\setminus C|\le\frac{2|\partial_G P|}{h},\qquad
 |\partial_G C|\le |\partial_G P|
 \qquad\text{and}\qquad h(G[C])\ge h/4.
\]
The graph \(G[C]\) remains bipartite.
Applying Lemma~\ref{lem:bipartite-completion} with \(h_0=h/4\)
gives \(K\) with \(|F|\le|\partial_G C|/d\le |\partial_G P|/d\) and
\(h(K)\ge h/8\). In particular, \(K\) is connected.
By \eqref{eq:cheeger-spectral},
the spectral gap at \(1\) is at least \(h^2/(128d^2)\).
Spectral symmetry gives the same gap at \(-1\).
\end{proof}

\subsection{Asymptotic comparison and the main theorem}

\begingroup
\setlength{\abovedisplayskip}{7pt plus 1pt minus 3pt}
\setlength{\belowdisplayskip}{7pt plus 1pt minus 3pt}
\setlength{\belowdisplayshortskip}{4pt plus 1pt minus 2pt}
\begin{proof}[Proof of Theorem~\ref{MainTheorem}]
Write \(d=|S|\) and choose \(0<h_1\le d\) with \(h(G_n)\ge h_1\).
By Lemma~\ref{lem:square-locality}, there are regularly
\(S\times S\)-labelled graphs \(H_n\) on \(V(G_n)\) such that
\[
 |E(G_n^2)\triangle E(H_n)|=o(|V(G_n)|)
\]
and \(h(H_n[X])\ge h_2\) for every component \(X\) of \(H_n\),
where \(h_2>0\) is independent of \(n\).

By Proposition~\ref{TwoEssentialComponentsProp} and
Lemma~\ref{lem:square-bridges}, for all sufficiently large \(n\)
we may choose components \(X_n,Y_n\) of \(H_n\) and a set
\(P_n\subseteq V(G_n)\) with
\[
 |V(G_n)\setminus P_n|=o(|V(G_n)|)
 \qquad\text{and}\qquad
 |\partial_{G_n}P_n|=o(|V(G_n)|).
\]

If \(X_n=Y_n\), Lemma~\ref{AbsoluteExpanderUpgrade} shows that
\(G_n\) itself is an absolute expander with gap at least
\(\delta^2/(4d^4)\) for all sufficiently large such \(n\), where
\(\delta=\min\{h_1,h_2/2\}\). We take \(\widetilde G_n=G_n\) and
\(C_n=V(G_n)\).

If \(X_n\ne Y_n\), Lemma~\ref{lem:square-bridges}\textup{(ii)}
gives a bipartite induced graph \(G_n[P_n]\) and the required
expansion in \(G_n\) with
constant \(h_1\). Lemma~\ref{BipartiteExpanderUpgrade} gives a
bipartite expander \(\widetilde G_n\) with nontrivial spectral gap
at least \(h_1^2/(128d^2)\). In this case let \(C_n\) be the vertex
set of the retained core.

Thus we may take
\[
 \rho=\min\left\{\frac{\delta^2}{4d^4},\frac{h_1^2}{128d^2}\right\}.
\]
In both cases, \(\widetilde G_n\) is regularly \(S\)-labelled and
\(C_n\subseteq V(\widetilde G_n)\subseteq V(G_n)\).
Moreover,
\[
 |V(G_n)\setminus C_n|=o(|V(G_n)|),\qquad
 |\partial_{G_n}C_n|=o(|V(G_n)|).
\]
Put \(W_n=\{x\in C_n:xs\in C_n\text{ for every }s\in S\}\),
where the endpoints are taken in \(G_n\).
Since \(|C_n\setminus W_n|\le|\partial_{G_n}C_n|\), the set \(W_n\)
has relative size tending to one in both graphs.
Every outgoing edge at a vertex of \(W_n\) is retained, so
\(G_n[W_n]=\widetilde G_n[W_n]\) as labelled graphs. This proves
approximate isomorphism, and Remark~\ref{rem:negligible-changes}
gives soficity.

For all sufficiently large \(n\) the construction leaves \(G_n\)
unchanged whenever \(\widetilde G_n\) is a \(\rho\)-absolute expander.
If no homomorphism \(\chi:\Gamma\to\{\pm1\}\) sends every \(s\in S\)
to \(-1\), Lemma~\ref{lem:odd-relator} rules out bipartite terms in
\((\widetilde G_n)\) for all sufficiently large \(n\). Thus
\(G_n=\widetilde G_n\) is then a \(\rho\)-absolute expander.
In all cases we may fill in or replace finitely many initial terms
by a suitable later term without affecting soficity or approximate
isomorphism.
\end{proof}

\begin{proof}[Proof of Corollary~\ref{IndNumbCorollary}]
For any induced subgraph \(H\) of \(G\), restricting a maximum
independent set of \(G\) to \(V(H)\) gives
\[
 0\le\alpha(G)-\alpha(H)\le |V(G)\setminus V(H)|.
\]
Applying this to the common induced subgraphs in
Definition~\ref{def:approximate-isomorphism} and dividing by the
respective vertex counts gives
\(i(G_n)-i(\widetilde G_n)=o(1)\).

As observed in Section~\ref{sec:preliminaries}, we have
\(i(\widetilde G_n)\le 1/2\), with equality for bipartite terms.
Thus infinitely many bipartite terms give
\(\limsup_{n\to\infty}i(G_n)=1/2\).
Otherwise, Lemma~\ref{lem:independence-bound} gives
\[
 \limsup_{n\to\infty}i(G_n)
 =\limsup_{n\to\infty}i(\widetilde G_n)
 \le\frac{1-\rho}{2-\rho}<\frac12.
\]
For the choice in the remark following Theorem~\ref{MainTheorem},
this bound holds for \(i(G_n)\) itself for all sufficiently large
\(n\), since then \(G_n=\widetilde G_n\).
The final assertion follows from Lemma~\ref{lem:odd-relator}
applied to \((\widetilde G_n)\).
\end{proof}

\endgroup
\begin{proof}[Proof of Corollary~\ref{LocalGlobalCorollary}]
Let \(\mathcal A\subseteq\mathcal U^S_{1,2}\) consist of the
rooted coloured balls in which the root has colour \(1\) and every
outgoing edge at the root ends at a vertex of colour \(2\). Then
\[
 i(G)=\max_{\mu\in Q^S_{1,2}(G)}\mu(\mathcal A).
\]
Indeed, for any colouring the vertices satisfying this condition
form an independent set. Conversely, colouring a maximum independent
set with colour \(1\) and its complement with colour \(2\) attains
the maximum.

Since \(|\mu(\mathcal A)-\nu(\mathcal A)|\le d_{\mathrm{TV}}(\mu,\nu)\),
we have
\[
 |i(G)-i(H)|\le d_{\mathrm H}\bigl(Q^S_{1,2}(G),Q^S_{1,2}(H)\bigr).
\]
Thus local-global convergence of \((G_n)\) implies convergence of
\((i(G_n))\). By the proof of Corollary~\ref{IndNumbCorollary},
the same holds for \((i(\widetilde G_n))\), where
\((\widetilde G_n)\) is the sequence given by
Theorem~\ref{MainTheorem}. On bipartite terms \(i(\widetilde G_n)=1/2\),
while on \(\rho\)-absolute terms \(i(\widetilde G_n)\) is at most
\((1-\rho)/(2-\rho)<1/2\). Hence only one of the two alternatives
can occur infinitely often. In the absolute case we may take
\(\widetilde G_n=G_n\) for all sufficiently large \(n\) by the remark
following Theorem~\ref{MainTheorem}.
\end{proof}
\section{Finite quotients and an arithmetic example}\label{sec:examples}

We exhibit a bipartite Cayley graph whose finite quotients include
both bipartite and absolute expanders. In this setting the dichotomy
of Theorem~\ref{MainTheorem} holds without modifying the quotient
graphs. The deciding factor is whether the bipartition descends
to the quotient.

For a finite quotient \(q:\Gamma\twoheadrightarrow Q\), let \(X_q\)
be the regularly \(S\)-labelled graph on \(Q\) with edges
\[
 x\xrightarrow{s}xq(s)\qquad(x\in Q,\ s\in S).
\]
In particular, labels with the same image in \(Q\) are retained
separately, and identity images give loops. Thus the degree remains
\(d=|S|\).

A homomorphism \(\chi:\Gamma\to\{\pm1\}\) \emph{descends} to \(Q\)
if \(\chi=\bar\chi\circ q\) for some homomorphism
\(\bar\chi:Q\to\{\pm1\}\), or equivalently if
\(\ker q\subseteq\ker\chi\).

\begin{theorem}\label{thm:residually-finite-dichotomy}
Let \(\Gamma\) be a group with property~\((T)\), let
\(S=S^{-1}\) be a nonempty finite generating set, and suppose that
there is a homomorphism \(\chi:\Gamma\to\{\pm1\}\) with
\(\chi(s)=-1\) for every \(s\in S\).
There is \(0<\rho<1\), depending only on \((\Gamma,S)\), such that
for every finite quotient \(q:\Gamma\twoheadrightarrow Q\)
exactly one of the following holds.
\begin{enumerate}[label=\textup{(\roman*)}]
\item \(\chi\) descends to \(Q\), and \(X_q\) is a
\(\rho\)-bipartite expander.
\item \(\chi\) does not descend to \(Q\), and \(X_q\) is a
\(\rho\)-absolute expander.
\end{enumerate}
If the finite quotient maps \(q_n:\Gamma\twoheadrightarrow Q_n\)
form a \emph{residual approximation}, meaning that for every
\(g\ne1\) one has \(q_n(g)\ne1\) for all sufficiently large \(n\),
then \((X_{q_n})\) is an expander sofic approximation of
\((\Gamma,S)\).
\end{theorem}

\begin{proof}
Choose \(0<\rho<1\) so that the property~\((T)\) estimate
in Section~\ref{sec:preliminaries} holds with \(\kappa=\rho\).
Fix a finite quotient \(q:\Gamma\twoheadrightarrow Q\).
The graph \(X_q\) is connected because \(q(S)\) generates \(Q\).
Consider the unitary representation of \(\Gamma\) on \(\ell^2(Q)\)
given by
\[
 (\pi(g)f)(x)=f(xq(g)).
\]
Its averaging operator is \(M_{X_q}\), and its invariant
vectors are the constant functions. Hence
\[
 \left\langle M_{X_q}f,f\right\rangle
 \le(1-\rho)\|f\|^2
 \qquad(f\perp\mathbf 1).
\]

If \(\chi=\bar\chi\circ q\), the two fibres of \(\bar\chi\)
give a bipartition of \(X_q\), since
\(\bar\chi(xq(s))=-\bar\chi(x)\) for every \(s\in S\).
By spectral symmetry, all eigenvalues of \(M_{X_q}\) other than
\(\pm1\) lie in \([-1+\rho,1-\rho]\).

If \(\chi\) does not descend, choose \(k\in\ker q\) with
\(\chi(k)=-1\). The twisted representation
\(g\mapsto\chi(g)\pi(g)\) has no nonzero invariant
vectors, since \(k\) acts as \(-I\). Its averaging operator is
\(-M_{X_q}\), because \(\chi(s)=-1\) for every \(s\in S\).
Applying the property~\((T)\) estimate to this representation
gives
\[
 \left\langle -M_{X_q}f,f\right\rangle
 \le(1-\rho)\|f\|^2
 \qquad(f\in\ell^2(Q)).
\]
Combining the two estimates gives
\(\sigma(M_{X_q}|_{\mathbf 1^\perp})\subseteq[-1+\rho,1-\rho]\).

For \(A\subseteq Q\) with \(0<|A|\le |Q|/2\), applying
the first estimate to
\(f=\mathbf 1_A-(|A|/|Q|)\mathbf 1\) yields
\[
 \frac{|\partial_{X_q}A|}{d}
 =\langle (I-M_{X_q})f,f\rangle
 \ge \rho |A|\left(1-\frac{|A|}{|Q|}\right)
 \ge \frac{\rho}{2}|A|.
\]
Thus \(h(X_q)\ge d\rho/2\) for every finite quotient.

Finally, suppose that \((q_n)\) is a residual approximation.
For fixed \(r\), the map \(q_n\) is injective on the
\((r+1)\)-ball about the identity in \(\Cay(\Gamma,S)\) for all
sufficiently large \(n\). This identifies the rooted labelled
\(r\)-balls, including all edges between boundary vertices.
By translation, every vertex of \(X_{q_n}\) then has the
required rooted neighbourhood.
\end{proof}

If \(\ker q_{n+1}\subseteq\ker q_n\) for all \(n\), then once
\(\chi\) descends to one quotient, it descends to every subsequent
quotient. The two alternatives can therefore occur infinitely often
in the same sequence only if the kernels do not form a descending
chain.

In the following example, descent of the determinant depends
on whether \(-1\) is a fourth power modulo an odd prime.

\begin{lemma}\label{ArithmeticLemma}
Let \(p\) be an odd prime. The equation \(\alpha^4=-1\) has a solution in
\(\mathbb F_p^{\times}\) if and only if \(p\equiv1\pmod8\).
\end{lemma}
\begin{proof}
If \(\alpha^4=-1\), then \(\alpha^8=1\) and \(\alpha^4\ne1\), so
\(\alpha\) has order \(8\). Hence \(8\mid(p-1)\). Conversely, if
\(8\mid(p-1)\), the cyclic group \(\mathbb F_p^{\times}\) contains
an element of order \(8\), whose fourth power is \(-1\).
\end{proof}

\begin{example}\label{ex:PGL4}
Consider
\[
 \Gamma=\mathrm{PGL}_4(\mathbb Z):=\mathrm{GL}_4(\mathbb Z)/\{\pm I\}.
\]
The group \(\mathrm{SL}_4(\mathbb Z)\) has property~\((T)\)
and has index two in \(\mathrm{GL}_4(\mathbb Z)\).
Since property~\((T)\) passes to finite extensions and quotients,
\(\Gamma\) also has property~\((T)\)
\cite{Bekka_de_la_Harpe_Valette_2008}.

Let \(D=\operatorname{diag}(1,1,1,-1)\), let \(P_1,P_2,P_3\) be the
permutation matrices of the adjacent transpositions, and write
\(E_{ij}=I+e_{ij}\) for \(i\ne j\). Put
\[
 S_0=\{D,P_1,P_2,P_3\}\cup\{E_{ij}D:i\ne j\},
\]
and let \(\Sigma\subset\Gamma\) be the image of \(S_0\cup S_0^{-1}\).
The identities \(E_{ij}=(E_{ij}D)D\), together with elementary
generation of \(\mathrm{SL}_4(\mathbb Z)\), show that \(\Sigma\)
generates \(\Gamma\). Every element of \(\Sigma\) has determinant
\(-1\). Since \(\det(-I_4)=1\), the determinant induces a character
\[
 \chi:\Gamma\longrightarrow\{\pm1\},
 \qquad \chi(s)=-1\quad(s\in\Sigma).
\]

For an odd prime \(p\), let \(Q_p\) be the image of \(\Gamma\)
under projective reduction modulo \(p\), and write
\[
 q_p:\Gamma\twoheadrightarrow Q_p\le\mathrm{PGL}_4(\mathbb F_p),
 \qquad [A]\longmapsto[A\bmod p].
\]
This is well defined since \(A\) and \(-A\) have the same projective
image.

These quotient maps form a residual approximation along any sequence
of distinct odd primes. Indeed, a nontrivial class in \(\Gamma\) has
a nonscalar integral representative \(A\). Some off-diagonal entry
of \(A\), or some difference of diagonal entries, is a nonzero
integer. For all but finitely many primes, the reduction of \(A\)
is therefore nonscalar, so \(q_p([A])\ne1\).

Put \(H=\ker\chi\). The reductions of the elementary matrices
generate \(\mathrm{SL}_4(\mathbb F_p)\), so
\(q_p(H)=\mathrm{PSL}_4(\mathbb F_p)\).
The two colour classes of \(\Cay(\Gamma,\Sigma)\) are \(H\) and
\([D]H\). Their images are disjoint precisely when
\(q_p([D])\notin q_p(H)\). Thus
\[
 \chi\text{ descends to }Q_p
 \quad\Longleftrightarrow\quad
 q_p([D])\notin\mathrm{PSL}_4(\mathbb F_p).
\]
Now \(q_p([D])\) belongs to \(\mathrm{PSL}_4(\mathbb F_p)\) exactly
when some scalar multiple of \(D\) modulo \(p\) has determinant \(1\).
Since \(\det(\alpha D)=-\alpha^4\), this amounts to solving
\(\alpha^4=-1\) in \(\mathbb F_p^\times\). With \(\rho\) as in
Theorem~\ref{thm:residually-finite-dichotomy},
Lemma~\ref{ArithmeticLemma} gives the following two cases.
\begin{enumerate}[label=\textup{(\roman*)}]
\item If \(p\equiv1\pmod8\), then
\(Q_p=\mathrm{PSL}_4(\mathbb F_p)\). The character \(\chi\)
does not descend, and \(X_{q_p}\) is a \(\rho\)-absolute expander.
\item If \(p\not\equiv1\pmod8\), \(\mathrm{PSL}_4(\mathbb F_p)\)
has index two in \(Q_p\). The character \(\chi\) descends, and
\(X_{q_p}\) is a \(\rho\)-bipartite expander.
\end{enumerate}
Dirichlet's theorem gives infinitely many primes in each of the
classes \(1\) and \(3\) modulo \(8\), so both alternatives occur
infinitely often in the single residual approximation obtained
by taking the odd primes in increasing order.
\end{example}

The sequence over all odd primes is not local-globally convergent.
By the proof of Corollary~\ref{LocalGlobalCorollary}, local-global
convergence would imply convergence of the normalised independence
numbers. Yet \(i(X_{q_p})=1/2\) for the bipartite terms, while
Lemma~\ref{lem:independence-bound} gives
\(i(X_{q_p})\le(1-\rho)/(2-\rho)<1/2\) for the absolute terms.

\section*{Acknowledgements}

The authors are grateful to Vadim Alekseev for many valuable discussions.

\bibliographystyle{plain}
\bibliography{references}

@misc{kun2019soficapproximationspropertyt,
      title={On sofic approximations of {Property (T)} groups}, 
      author={G{\'a}bor Kun},
      year={2019},
      eprint={1606.04471},
      archivePrefix={arXiv},
      primaryClass={math.CO},
      note={arXiv:1606.04471v5},
      url={https://arxiv.org/abs/1606.04471}, 
}

@article{Gromov1999,
  author = {Gromov, Misha},
  title = {Endomorphisms of symbolic algebraic varieties},
  journal = {Journal of the European Mathematical Society},
  year = {1999},
  volume = {1},
  number = {2},
  pages = {109--197},
  doi = {10.1007/PL00011162},
  url = {https://eudml.org/doc/277515}
}

@article{weiss2000sofic,
  author  = {Weiss, Benjamin},
  title   = {Sofic groups and dynamical systems},
  journal = {Sankhy{\=a}: The Indian Journal of Statistics, Series A},
  volume  = {62},
  number  = {3},
  pages   = {350--359},
  year    = {2000}
}

@article{SparseGraphs,
author = {Bollobás, Béla and Riordan, Oliver},
title = {Sparse graphs: Metrics and random models},
journal = {Random Structures \& Algorithms},
volume = {39},
number = {1},
pages = {1-38},
doi = {https://doi.org/10.1002/rsa.20334},
url = {https://onlinelibrary.wiley.com/doi/abs/10.1002/rsa.20334},
eprint = {https://onlinelibrary.wiley.com/doi/pdf/10.1002/rsa.20334},
year = {2011} 
}

@article{hatami2014limits,
  title={Limits of locally--globally convergent graph sequences},
  author={Hatami, Hamed and Lov{\'a}sz, L{\'a}szl{\'o} and Szegedy, Bal{\'a}zs},
  journal={Geometric and Functional Analysis},
  volume={24},
  number={1},
  pages={269--296},
  year={2014},
  publisher={Springer}
}

@article{abert2012dynamical,
  title={Dynamical properties of profinite actions},
  author={Ab{\'e}rt, Mikl{\'o}s and Elek, G{\'a}bor},
  journal={Ergodic Theory and Dynamical Systems},
  volume={32},
  number={6},
  pages={1805--1835},
  year={2012},
  publisher={Cambridge University Press}
}

@article{pestov2008hyperlinear,
  title={Hyperlinear and sofic groups: a brief guide},
  author={Pestov, Vladimir G},
  journal={Bulletin of Symbolic Logic},
  volume={14},
  number={4},
  pages={449--480},
  year={2008},
  publisher={Cambridge University Press}
}

@inproceedings{thom2018finitary,
  title={Finitary approximations of groups and their applications},
  author={Thom, Andreas},
  booktitle={Proceedings of the International Congress of Mathematicians 2018},
  pages={1779--1799},
  year={2018},
  organization={World Scientific}
}

@article{alekseev2025geometric,
  title={Geometric Property ({T}) for box spaces and sofic approximations},
  author={Alekseev, Vadim and Drigalla, Stefan},
  journal={arXiv preprint arXiv:2511.16515},
  year={2025}
}

@article{schramm2008hyperfinite,
  author = {Schramm, Oded},
  title = {Hyperfinite graph limits},
  journal = {Electronic Research Announcements in Mathematical Sciences},
  volume = {15},
  pages = {17--23},
  year = {2008},
  doi = {10.3934/era.2008.15.17}
}

@book{Bekka_de_la_Harpe_Valette_2008,
  address={Cambridge},
  series={New Mathematical Monographs},
  title={Kazhdan's Property ({T})},
  publisher={Cambridge University Press},
  author={Bekka, Bachir and de la Harpe, Pierre and Valette, Alain},
  year={2008}
}

@book{kowalski2019introduction,
  title={An introduction to expander graphs},
  author={Kowalski, Emmanuel},
  year={2019},
  publisher={Soci{\'e}t{\'e} math{\'e}matique de France Paris}
}

@article{hoory2006expander,
  title={Expander graphs and their applications},
  author={Hoory, Shlomo and Linial, Nathan and Wigderson, Avi},
  journal={Bulletin of the American Mathematical Society},
  volume={43},
  number={4},
  pages={439--561},
  year={2006}
}

@article{abert2026space,
  title={The space of actions, partition metric and combinatorial rigidity},
  author={Ab{\'e}rt, Mikl{\'o}s and Elek, G{\'a}bor},
  journal={Groups, Geometry, and Dynamics},
  volume={20},
  number={1},
  pages={1--20},
  year={2026}
}

@misc{OpenAI2026TenAdvances,
  author = {{OpenAI}},
  title  = {Ten Advances in Mathematics and Theoretical Computer Science},
  year   = {2026},
  note   = {Version updated 6 August 2026. Chapter 3, Nonsofic groups exist},
  url    = {https://cdn.openai.com/pdf/ten-proofs-oai.pdf}
}

@misc{kunThom2019inapproximability,
  author        = {Kun, G{\'a}bor and Thom, Andreas},
  title         = {Inapproximability of actions and {Kazhdan}'s property {(T)}},
  year          = {2019},
  howpublished  = {arXiv:1901.03963v3},
  note          = {Revised 4 August 2026},
  eprint        = {1901.03963},
  archivePrefix = {arXiv},
  primaryClass  = {math.GR},
  doi           = {10.48550/arXiv.1901.03963},
  url           = {https://arxiv.org/abs/1901.03963v3}
}

@misc{alekseevThom2026centralizers,
  author        = {Alekseev, Vadim and Thom, Andreas},
  title         = {Centralizers of sofic approximations of {Kazhdan} groups},
  year          = {2026},
  howpublished  = {arXiv:2608.05362v1},
  eprint        = {2608.05362},
  archivePrefix = {arXiv},
  primaryClass  = {math.GR},
  doi           = {10.48550/arXiv.2608.05362},
  url           = {https://arxiv.org/abs/2608.05362v1}
}
\end{document}